\documentclass[lettersize,journal]{IEEEtran}
\usepackage{amsmath,amsfonts}
\usepackage{algorithmic}
\usepackage{algorithm}
\usepackage{array}
\usepackage[caption=false,font=normalsize,labelfont=sf,textfont=sf]{subfig}
\usepackage{textcomp}
\usepackage{stfloats}
\usepackage{url}
\usepackage{verbatim}
\usepackage{graphicx}
\usepackage{cite}
\usepackage{amsmath,amssymb,amsfonts}
\usepackage{booktabs}
\usepackage{multirow}
\usepackage{xcolor}
\usepackage{hyperref}

\usepackage{url}
\usepackage{verbatim}
\usepackage{graphicx}

\begin{document}

%


\title{A Case for Forecast-Free Energy Management in Campus and AI Data Center Microgrids Using Online Convex Learning}


\author{Fuat Can Beylunio\u{g}lu,~\IEEEmembership{Member,~IEEE},
	and~Mostafa Farrokhabadi,~\IEEEmembership{Senior Member,~IEEE},
    Samira Ebrahimi Kahou%
	\thanks{The authors are with the Department of Electrical and Software Engineering, Schulich School of Engineering, University of Calgary, Calgary, AB T2N 1N4, Canada (e-mail: fuatcan.beylunioglu@ucalgary.ca; mostafa.farrokhabadi@ucalgary.ca; samira.ebrahimikahou@ucalgary.ca).}
}

\markboth{Beylunio\u{g}lu  \MakeLowercase{\textit{et al.}}: Benchmarking OCL for Campus and Data Center Microgrids}%
{Shell \MakeLowercase{\textit{et al.}}: A Sample Article Using IEEEtran.cls for IEEE Journals}


\maketitle


\begin{abstract}
	University campus microgrids and data centers with dispatchable generation require scheduling of local generators and battery storage under uncertain operating conditions. Predict-and-optimize-based controllers for this task can be expensive to deploy due to forecasting requirements and repeatedly solved optimization problems. This study examines online convex learning (OCL), a lightweight feedback-based approach that does not require forecasts and supports frequent updates as a competitive alternative. The model is benchmarked against forecaster-based, persistence-based, and perfect-information rolling-horizon mixed-integer quadratic programming (MIQP) controllers for squared grid-exchange minimization as a proxy for self-consumption maximization. Campus demand and photovoltaic (PV) data are examined alongside synthetic AI data center loads representing inference and training workloads, with sub-hourly load fluctuations derived from residential energy and GPU power measurements. Experiments vary base power generation, battery sizing, within-hour variability, forecast accuracy, and update frequency. The results show that OCL matches or outperforms forecaster-based MIQP on campus demand once base generation capacity reaches median net demand and on AI inference demand over most of the tested range, and performs on par with it on AI training demand. In these ranges, alternating periods of surplus and deficit create opportunities for battery actions to substantially reduce grid exchanges, and more frequent feedback improves OCL's response to short-term fluctuations. OCL's superior performance in experiments without storage indicates that the advantage of the perfect-information benchmark stems mainly from scheduling the battery with hindsight.
\end{abstract}


\section{Introduction}\label{sec:intro}
Rolling-horizon optimization with forecasts is the standard approach to microgrid energy management, yet its benefit over simpler controllers is rarely examined. Such forecast-based controllers carry deployment, licensing and maintenance costs \cite{darby2012mpc}, and the required investment can exceed the expected savings \cite{sturzenegger2015model}. However, the gain may come not from planning ahead but from rapid responses. In AI data centers, GPU workloads cause power swings within seconds to minutes \cite{mao2026online,vercellino2026measurement}, while forecasting is mostly done at hourly or coarser resolution \cite{haben2021review}, and holding each decision for an hour leaves this variation uncorrected. 
Running the optimizer every minute is computationally impractical since a single solve often takes over 30s and forecasts gain little over persistence \cite{taylor2008evaluation}.\footnote{One-minute MIQP was not pursued since in preliminary tests with 360 binary variables per solve, forecast-based solves did not reach a 1\% optimality gap within 30s.}

A simple feedback controller such as online convex learning (OCL) may capture most of this gain at a fraction of the resource, implementation, and computation costs. While predict-and-optimize approaches forecast uncertain parameters before solving an optimization problem, OCL updates decisions from observed losses and projects them onto the feasible operating region without forecasts of future conditions. The gradient-based, forecast-free updates support frequent responses to short-term fluctuations, but do not reserve battery capacity for future conditions. Its relative performance depends on whether immediate balancing offers greater benefit than planning for future conditions. Local generation, battery capacity, and the timing of surplus and deficit periods determine this balance, while forecast error influences the value of lookahead.

Assessing this balance requires comparing OCL with both practical forecast-based scheduling and perfect-information optimization. Theoretical guarantees and oracle comparisons provide useful references but do not establish competitiveness against controllers using imperfect forecasts. OCL is therefore benchmarked against rolling-horizon mixed-integer quadratic programming (MIQP) supplied with forecasted, persistence-based, and realized future inputs. The oracle provides a perfect-information reference within the selected horizon and control resolution, without necessarily bounding total loss over the evaluation period.

This balance is examined in a university campus and two AI data center (AIDC) scenarios that combine substantial firm base generation with an incentive to minimize grid exchange. Campus microgrids often have dispatchable on-site generation, such as CHP plants, and are subject to asymmetrical import vs. export tariffs, thus incentivizing operators to maximize self-consumption \cite{hajian2025stochastic}. Similarly, AIDC microgrids face limited grid capacity and long interconnection delays, which encourage them to serve their large loads with dedicated generation, such as a small modular reactor (SMR) and storage~\cite{enriquez2025bridging}. In both settings, squared grid-exchange minimization serves as a proxy for self-consumption maximization, and firm generation near typical demand creates the alternating surplus and deficit periods in which immediate balancing may compete with planning.

%
AIDC profiles are constructed in this study as there is no public dataset that records within-hour demand. Data centre datasets such as Marconi100 \cite{borghesi2023m100}, NREL ESIF \cite{vercellino2026dataset}, and Google's cluster power traces \cite{sakalkar2020data} record high-resolution power, but they mix workloads or use measurement boundaries that differ from those of dedicated AI facilities; Marconi100, for example, includes scientific jobs, system services, and AI workloads. Conversely, AI traces such as AcmeTrace \cite{hu2024characterization} and BurstGPT \cite{wang2025burstgpt} capture AI-specific activity but not electrical demand. Combining these workload traces with GPU power measurements yields separate training and inference scenarios with controlled within-hour variability.

This study contributes to the literature by
\begin{itemize}
	\item evaluating forecast-free OCL against forecast-based, persistence-based, and oracle rolling-horizon MIQP benchmarks for squared grid-exchange minimization in campus, AI training, and AI inference microgrids,
	\item identifying operating ranges in which OCL outperforms forecast-based MIQP by varying  generation capacity, battery sizing, within-hour variability, and forecast error, quantifying breakeven forecast-error thresholds,
	\item distinguishing performance at a common hourly control resolution from the additional benefits of more frequent OCL feedback relative to hourly MIQP scheduling,
	\item addressing the lack of public AIDC demand data at one-minute resolution by constructing training and inference profiles from public workload traces and GPU power measurements, with adjustable within-hour variability.
\end{itemize}

The following subsection reviews related work. Section \ref{sec:method} presents the scheduling problem and OCL formulation, followed by the datasets, system parameters, forecasting models, benchmarks, and evaluation metrics. Section \ref{sec:res} discusses the results, and Section \ref{sec:conclusion} concludes the paper.

\subsection{Related Work}
\subsubsection{OCL and Variants}
Online convex optimization (OCO) provides a framework for making sequential decisions using only historical information about losses or operating conditions. It was first introduced by Zinkevich as an online gradient descent method with regret guarantees \cite{zinkevich2003online}. Since standard OCO uses no information about future losses, later work examined whether predictions can improve it.  Mohri and Yang showed that informative adaptive predictions can accelerate OCO \cite{mohri2016accelerating}. Lesage-Landry et al. used predicted gradients for demand response \cite{lesage2020predictive}, while Li and Li incorporated multi-step predictions into smoothed OCO \cite{li2020leveraging}. The guarantees of Mohri and Yang and of Li and Li tighten as predictions improve, while Lesage-Landry et al. apply predictions only when they meet descent conditions.


\subsubsection{Power Systems Applications}
Online power-system controllers address coupled network variables and changing conditions. Early studies considered optimal power flow with renewables and controllable generation \cite{kim2014online,dall2016optimal}. Later work used voltage measurements to coordinate distributed energy resources through incentives \cite{zhou2017incentive} and primal-dual updates to coordinate virtual power plants providing regulation services \cite{dall2017optimal}. Bernstein et al. developed a feedback-based optimization framework that represents network states as functions of controllable inputs and disturbances, and incorporates measurements into primal-dual updates \cite{bernstein2019online}. Chen et al. reduced dependence on accurate network models through measurement-based gradient estimation \cite{chen2020model}, while Dominguez-Garcia et al. combined projected stochastic gradients with online voltage-sensitivity estimation for voltage regulation \cite{dominguez2023online}.

Hybrid approaches combine advance scheduling with real-time control. Lesage-Landry et al. used hourly MILP with averaged data to set scheduling objectives, followed by penalty-based OCO to track them under time-varying constraints \cite{lesage2019online}. For aggregate EV charging, Yan et al. constructed a feasible flexibility region through offline convex optimization and used Lyapunov drift-plus-penalty control with virtual queues for real-time decisions \cite{yan2023real}.

\subsubsection{Data Center and Campus Microgrid}
Lyapunov optimization has been used for data center energy management without forecasts. Urgaonkar et al. applied it to battery operation and grid imports \cite{urgaonkar2011optimal}. Yu et al. extended the method to workload allocation and energy scheduling across multiple data center microgrids \cite{yu2016distributed}, and Huang et al. added workload admission and electricity sharing within regional clusters \cite{huang2024online}.

Other work schedules with forecasts over a rolling horizon. Dabbagh et al. planned battery operation and workload postponement for a data center with demand built from Google workload traces \cite{dabbagh2017shaving}. Yang et al. added online learning and electricity-price and PV forecasts to manage interconnected data centers with PV and storage \cite{yang2026decision}. On campuses, rolling-horizon MILP was applied to battery operation and grid exchanges \cite{yoldas2022dynamic} and, with predicted inputs, to energy arbitrage \cite{stevenson2024datadriven}, while MPC with neural-network forecasts was used for peak shaving \cite{mary2025robust}. Kim et al. instead optimized cost over net-consumption scenarios built from campus measurements \cite{kim2022learning}.

These studies schedule at hourly or coarser resolution, whereas AI data centers add power variations within the hour. Mao et al. used online feedback optimization and distributed storage to regulate voltages and mitigate such fluctuations, evaluating LLM-inference GPU traces scaled to an assumed facility demand of 1--4 MW \cite{mao2026online}. Their results show that storage can reduce the grid impact of AI computing, and their scaling step shows that device-level GPU measurements do not directly give facility demand.

\section{Methodology}\label{sec:method}

\subsection{Problem Formulation}

This study considers a grid-connected microgrid that consists of a PV generator, a BESS, and a dispatchable base generator. At each time step, $t\in\mathcal{T}=\{1,2,\dots,T\}$, the power balance is given by
\begin{equation}
	d_t =
	p^{\mathrm{grid}}_t
	+ p^{\mathrm{base}}_t
	+ pv_t
	+ p^{\mathrm{dis}}_t
	- p^{\mathrm{ch}}_t,
	\quad \forall t \in \mathcal{T},
	\label{eq:power_balance}
\end{equation}
where $d_t$ and $pv_t$ are external operating parameters denoting power demand and PV generation at time $t$, respectively. The variables $p^{\mathrm{base}}_t$, $p^{\mathrm{ch}}_t$, and $p^{\mathrm{dis}}_t$ are the controllable base-generator output and battery charging and discharging power, respectively. Grid power exchange, $p^{\mathrm{grid}}_t$, is determined implicitly by \eqref{eq:power_balance}. A positive value of $p^{\mathrm{grid}}_t$ indicates grid import, whereas a negative value indicates power export.

The microgrid power management problem is solved over a horizon of $H$ time steps beginning at time $t$ and is formulated as
\begin{subequations}
	\label{eq:milp}
	\begin{align}
		\min_{\substack{
				p^{\mathrm{ch}}_{h},p^{\mathrm{dis}}_{h},
				p^{\mathrm{base}}_{h},\\
				p^{\mathrm{grid}}_{h},e_{h+1},z_{h}
		}}
		&\sum_{h=0}^{H-1}
		\left(p^{\mathrm{grid}}_{t+h}\right)^2
		\label{eq:MIQP_objective} \\[2mm]
		\hat{d}_{t+h}
		&= \widehat{pv}_{t+h}
		+ p^{\mathrm{base}}_{t+h}
		+ p^{\mathrm{dis}}_{t+h}
		- p^{\mathrm{ch}}_{t+h}
		+ p^{\mathrm{grid}}_{t+h},
		\label{eq:milp_balance} \\
		e_{t+h+1}
		&= e_{t+h}
		+ \eta^{\mathrm{ch}}p^{\mathrm{ch}}_{t+h}\Delta t
		- \frac{1}{\eta^{\mathrm{dis}}}p^{\mathrm{dis}}_{t+h}\Delta t,
		\label{eq:milp_soc} \\
		\underline{p}^{\mathrm{base}} &\leq p^{\mathrm{base}}_{t+h}
		\leq \bar{p}^{\mathrm{base}},
		\label{eq:milp_gas} \\
		R^{\mathrm{base}}\Delta t &\geq \left|p^{\mathrm{base}}_{t+h}-p^{\mathrm{base}}_{t+h-1}\right|,
		\label{eq:milp_ramp} \\
		0 &\leq p^{\mathrm{ch}}_{t+h}
		\leq \bar{p}^{\mathrm{ch}},
		\label{eq:milp_ch} \\
		0 &\leq p^{\mathrm{dis}}_{t+h}
		\leq \bar{p}^{\mathrm{dis}},
		\label{eq:milp_dis} \\
		\underline{e} &\leq e_{t+h+1}
		\leq \bar{e},
		\label{eq:milp_e} \\
		p^{\mathrm{ch}}_{t+h}
		&\leq z_{t+h}\bar{p}^{\mathrm{ch}},
		\label{eq:binary_charge} \\
		p^{\mathrm{dis}}_{t+h}
		&\leq (1-z_{t+h})\bar{p}^{\mathrm{dis}},
		\label{eq:binary_discharge} \\
		z_{t+h} &\in \{0,1\},
		\label{eq:binary_var} \\
		&\forall h=0,\ldots,H-1.
		\notag
	\end{align}
\end{subequations}
Here, $\hat{d}_{t+h}$ and $\widehat{pv}_{t+h}$ denote the demand and PV inputs supplied to the scheduling model. The initial stored energy $e_1$ is set to half of its maximum capacity, and each subsequent solve starts from the battery energy resulting from the previously applied action. Two base-generation configurations are considered. In the campus case, the base generator represents a combined heat and power (CHP) unit and is dispatchable within \eqref{eq:milp_gas}--\eqref{eq:milp_ramp}, with minimum output $\underline{p}^{\mathrm{base}}=0.3\,\bar{p}^{\mathrm{base}}$ and ramp rate $R^{\mathrm{base}}$,  set to 5\% of $\bar{p}^{\mathrm{base}}$ per minute, where $p^{\mathrm{base}}_{t-1}$ is the previously applied output. At hourly resolution, this limit exceeds the operating range, so it restricts only one-minute OCL. In the AIDC cases, it represents a constant base generator, e.g., a small modular nuclear reactor, operating at constant output, i.e., $p^{\mathrm{base}}_{t}=\bar{p}^{\mathrm{base}}$, so ramp constraints do not apply. The battery is then the only controllable resource, and surplus base generation that cannot be stored is exported. 

The problem in \eqref{eq:milp} is solved over the $H$ control intervals from $t$ to $t+H-1$, with battery energy tracked through $t+H$, and $t$ is advanced at each iteration of the rolling-horizon procedure in Section~\ref{sec:receding}. The objective \eqref{eq:MIQP_objective} minimizes squared grid exchange, penalizing both imports and exports. Constraints \eqref{eq:milp_balance} and \eqref{eq:milp_soc} define the power balance and battery dynamics, where $e_t$ is stored battery energy at time $t$, $\Delta t$ is the control-interval duration in hours, and $\eta^{\mathrm{ch}}$ and $\eta^{\mathrm{dis}}$ are the charging and discharging efficiencies. Constraints \eqref{eq:milp_gas}--\eqref{eq:milp_e} enforce the base generator limits, battery power, and stored energy, and \eqref{eq:binary_charge}--\eqref{eq:binary_var} prevent simultaneous charging and discharging.

The objective serves as a proxy for self-consumption maximization, i.e., using as much local generation on site as possible, which is the operating goal in both settings discussed in Section \ref{sec:intro}. Therefore, minimizing grid exchange keeps the microgrid close to self-sufficient in either setting.

\subsection{Online Convex Learning Formulation}

The OCL procedure is formulated as a projected-gradient method with a time-varying loss function. At each time step, OCL selects an action, observes the realized system parameters, computes the resulting loss and its gradient, and then updates the current action to obtain the next decision. In contrast to the rolling-horizon MIQP formulation, OCL does not require forecasts over a future lookahead window.

The OCL decision vector for the problem in \eqref{eq:milp} is,
\begin{equation}
	x_t =
	\left[
	p^{\mathrm{base}}_t,
	p^{\mathrm{b}}_t
	\right]^T,
	\label{eq:online_vector}
\end{equation}
where
$p^{\mathrm{ch}}_t=\max\{p^{\mathrm{b}}_t,0\}$
and
$p^{\mathrm{dis}}_t=\max\{-p^{\mathrm{b}}_t,0\}$. For the AIDC cases, $p^{\mathrm{base}}_t$ is fixed at $\bar{p}^{\mathrm{base}}$ and the decision vector reduces to $x_t = p^{\mathrm{b}}_t$.
With positive battery power representing charging, \eqref{eq:power_balance} can be rewritten as,
\begin{equation}
	d_t =
	p^{\mathrm{grid}}_t
	+ p^{\mathrm{base}}_t
	+ pv_t
	- p^{\mathrm{b}}_t.
\end{equation}
At each time step, the action $x_t$ is chosen before the system parameters $pv_t$ and $d_t$ are revealed. After these values are observed, the instantaneous loss is calculated as
\begin{equation}
	\ell_t(x_t)
	=
	\left(p^{\mathrm{grid}}_t\right)^2
	=
	\left(
	d_t-pv_t-p^{\mathrm{base}}_t+p^{\mathrm{b}}_t
	\right)^2,
	\label{eq:ocl_loss}
\end{equation}
which is the same squared grid exchange that the MIQP objective \eqref{eq:MIQP_objective} sums over its horizon, evaluated for a single time step. Its quadratic form penalizes large exchanges more heavily and provides a smooth gradient for the OCL update.

The candidate action for the next step is computed using gradient descent and then projected onto the feasible set:
\begin{subequations}
	\begin{align}
		y_{t+1}
		&= x_t-\alpha\nabla\ell_t(x_t),\\
		x_{t+1}
		&= \operatorname{proj}_{\mathcal{X}_{t+1}}
		\left(y_{t+1}\right),
		\label{eq:ocl_projection}
	\end{align}
\end{subequations}
where $\alpha$ is the learning rate tuned on the training set using Optuna for each setting. The feasible set $\mathcal{X}_t$ incorporates the base-generation limit, battery limits, and available storage.
With positive battery power representing charging, this set is,
\begin{equation}
	\mathcal{X}_t
	=
	[\underline{p}^{\mathrm{base}}_t,\overline{p}^{\mathrm{base}}_t]
	\times
	[\underline{p}^{\mathrm{b}}_t,
	\overline{p}^{\mathrm{b}}_t],
	\label{eq:ocl_feasible_set}
\end{equation}
where
\begin{subequations}
	\label{eq:ocl_battery_bounds}
	\begin{align}
		\underline{p}^{\mathrm{base}}_t
		&=
		\max\left\{\underline{p}^{\mathrm{base}},\,
		p^{\mathrm{base}}_{t-1}-R^{\mathrm{base}}\Delta t\right\},\\
		\overline{p}^{\mathrm{base}}_t
		&=
		\min\left\{\bar{p}^{\mathrm{base}},\,
		p^{\mathrm{base}}_{t-1}+R^{\mathrm{base}}\Delta t\right\},\\
		\underline{p}^{\mathrm{b}}_t
		&=
		-\min\left\{\bar{p}^{\mathrm{dis}},\,
		\eta^{\mathrm{dis}}(e_t-\underline{e})/\Delta t\right\},\\
		\overline{p}^{\mathrm{b}}_t
		&=
		\min\left\{\bar{p}^{\mathrm{ch}},\,
		(\bar{e}-e_t)/(\eta^{\mathrm{ch}}\Delta t)\right\}.
	\end{align}
\end{subequations}
The lower bound limits discharge according to the available stored energy, while the upper bound limits charging according to the remaining battery capacity. Euclidean projection onto $\mathcal{X}_t$ is therefore performed by clamping each decision component to its corresponding interval. For the next action, $\mathcal{X}_{t+1}$ is constructed using the updated battery energy $e_{t+1}$. The OCL algorithm is presented in Algorithm \ref{alg:advanced_ocl}.

\begin{algorithm}[t]
	\caption{OCL for Energy Scheduling}
	\label{alg:advanced_ocl}
	\begin{algorithmic}[1]
		\STATE Initialize feasible battery energy $e_1$
		and learning rate $\alpha$.
		\STATE Construct $\mathcal{X}_1$ using $e_1$
		and choose $x_1\in\mathcal{X}_1$.
		\FOR{$t=1,\ldots,T$}
		\STATE Apply dispatch decision $x_t$.
		\STATE Observe realized demand $d_t$
		and PV generation $pv_t$.
		\STATE Compute loss $\ell_t(x_t)$
		and gradient $\nabla\ell_t(x_t)$.
		\STATE Update battery energy $e_{t+1}$
		using \eqref{eq:milp_soc} with $h=0$.
		\IF{$t<T$}
		\STATE Compute candidate action
		$y_{t+1}=x_t-\alpha\nabla\ell_t(x_t)$.
		\STATE Construct $\mathcal{X}_{t+1}$
		using $e_{t+1}$.
		\STATE Compute projected decision
		$x_{t+1}
		=\operatorname{proj}_{\mathcal{X}_{t+1}}
		(y_{t+1})$.
		\ENDIF
		\ENDFOR
	\end{algorithmic}
\end{algorithm}

The remainder of this section describes the datasets, experimental design, and evaluation metrics used to compare OCL with the benchmark models. 

\subsection{Dataset Construction}

\subsubsection{Campus Data}
Hourly demand and PV measurements from the University of Calgary's main campus were converted to one-minute profiles by interpolating between hourly observations and adding within-hour fluctuations derived from the one-minute household demand and PV measurements of the HEMStoEC dataset in Portugal~\cite{ruano2024home}. Each household channel (demand and PV) was normalized by its 99.9th percentile, and residuals were obtained by subtracting its interpolated hourly profile and removing the mean within each hour. These residuals were matched to the campus calendar and added to the normalized campus profiles using separate amplitudes for demand and PV. Hourly corrections preserved the original measured means. Negative PV values were clipped to zero, and affected hours were rescaled to restore their means. The resulting profiles were scaled using demand and PV reference capacities of 16.5 and 8.25 MW, respectively.

\begin{figure}
	\centering
	\includegraphics[width=0.9\linewidth]{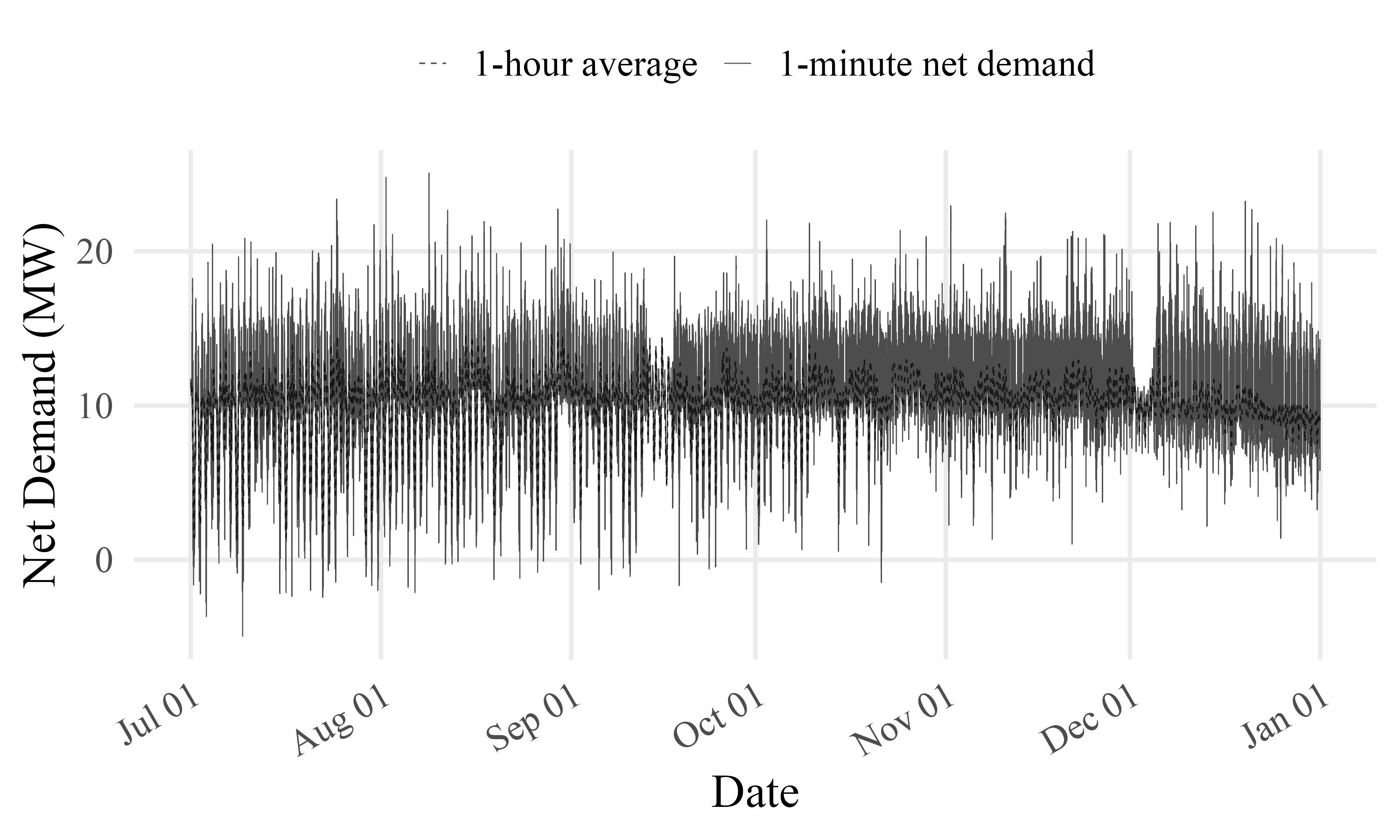}
	\caption{Campus net load in study period}
	\label{fig:test_campus}
\end{figure}

\subsubsection{AIDC Inference Workload}

The measured inference power traces are only three minutes long, so hour-long profiles were built by stitching short measured segments together. The order of these segments determines how smoothly power changes within the hour, so it was tuned to match a simulated inference facility profile from DIPLOEE~\cite{vercellino2026measurement}. The next segment was drawn from the same request-rate group (user queries served per second) as the current one with a chosen probability. A higher value resulted in a smoother profile and a lower one in more abrupt changes. A value of 0.70 was chosen to match the smoothness of the simulated profile, which was measured by the autocorrelation of within-hour fluctuations. The size of the fluctuations was set separately so that within-hour variation accounts for 3\% of total variance as in the simulated profile. The resulting profiles matched the simulated behaviour over 5 to 30 minutes, but were smoother at one minute because most consecutive minutes fell within the same segment.


Hourly mean demand was derived from the total BurstGPT tokens submitted in each hour, $W_h$, as $H_h = P_{\mathrm{idle}} + (P_{\mathrm{nom}}-P_{\mathrm{idle}})u_h$, where $u_h=\min\{\max\{(W_h-q_{01})/(q_{99}-q_{01}),0\},1\}$; $q_{01}$ and $q_{99}$ are the 1st and 99th percentiles of $W_h$, and $P_{\mathrm{nom}}=100$~MW and $P_{\mathrm{idle}}=20$~MW are assumed.

The published BurstGPT trace contains two blocks of duplicated days (ten days in total), all of which fall in the training window, so the test window contains no duplicated data. Each hour-long profile was centered within the hour to obtain zero-mean residuals $z_{h,k}$, and the preliminary one-minute demand was constructed as
\begin{equation}
	\widetilde{P}_{h,k}
	=
	H_h\left(1+ a_I f_\sigma z_{h,k}\right),
\end{equation}
where $a_I=0.0932$ is the calibrated baseline amplitude and $f_\sigma$ scales within-hour variability, with $f_\sigma=1$ defining the baseline. Negative values were clipped to zero, and each hour was rescaled to preserve its target mean $H_h$.

\subsubsection{AIDC Training Workload}

The synthetic training profile combines Seren GPU job schedules from AcmeTrace \cite{hu2024characterization} with within-hour power fluctuations from NLR training measurements \cite{vercellino2026measurement}. It represents an assumed facility-scale scenario rather than measured Seren demand.

Hourly training activity was defined as $u_h=\min\{a_h/2048,1\}$, where $a_h$ is the average number of allocated GPUs during hour $h$, accounting for each job's active duration, and 2,048 GPUs is the Seren cluster capacity. The facility is assumed to be the Seren cluster scaled up to 294,912 H100-class GPUs, with jobs scaled proportionally so that $u_h$ is unchanged. This represents allocated GPU activity rather than computational utilization. Hourly mean demand was then defined as,
\begin{equation}
	H_h =
	P_{\mathrm{idle}}
	+(P_{\mathrm{nom}}-P_{\mathrm{idle}})u_h,
\end{equation}
with assumed values $P_{\mathrm{nom}}=500$~MW and
$P_{\mathrm{idle}}=75$~MW, corresponding to approximately 1.7~kW per GPU including cooling and networking.

NLR LLaMA-2-70B LoRA and Stable Diffusion power measurements were averaged to one minute and trimmed at each end by the larger of one minute and 5\% of the run duration. Each retained run was standardized using its own mean and population standard deviation, then divided into non-overlapping 60-minute templates. For each hour, a template and circular shift were randomly selected using a fixed seed, and the template was centered to obtain zero-mean residuals $z_{h,k}$. The preliminary demand was,
\begin{equation}
	\widetilde{P}_{h,k}
	=
	H_h\left(1+a_T u_h f_\sigma z_{h,k}\right),
\end{equation}
where $a_T = 0.0845$ is the mean within-run coefficient of variation of the retained NLR training runs, so that $f_\sigma = 1$ reproduces the measured within-hour variability. The amplitude $a_T u_h f_\sigma$ was capped at 0.30. The factor $u_h$ reduces fluctuations at low activity and eliminates them when no GPUs are allocated. As for inference, negative values were clipped and hourly means were restored by rescaling.


The AIDC profiles are not validated against a measured facility in this study as, to the authors' knowledge, there are no public facility-level AIDC measurements. The data centre measurements in the literature come from HPC or general-purpose cloud facilities \cite{sakalkar2020data} and cannot substitute for AI facilities, whose profiles differ from conventional data centres \cite{nerc2025characteristics}. Existing studies mostly build AIDC demand from device-level measurements, e.g., by scaling LLM-inference GPU traces to an assumed 1--4~MW facility \cite{mao2026online}. Here, hourly facility demand is inferred from real training job schedules and inference requests instead. The findings rely on the presence of the within-hour fluctuations rather than their exact shape since one-minute OCL can respond to them, whereas hourly MIQP receives the same hourly inputs regardless. Their size was varied from half to twice the baseline through $f_\sigma$ to test whether the conclusions depend on it.




\textit{Train/test split:} The data is split chronologically into train and test, where campus uses Jan--Jun and Jul-Dec 2023, AIDC inference uses Nov 2023-Jan 2024 and Feb 2024, and AIDC training uses Mar-May and Jun-Jul 2023.
\begin{figure}
	\centering
	\includegraphics[width=0.9\linewidth]{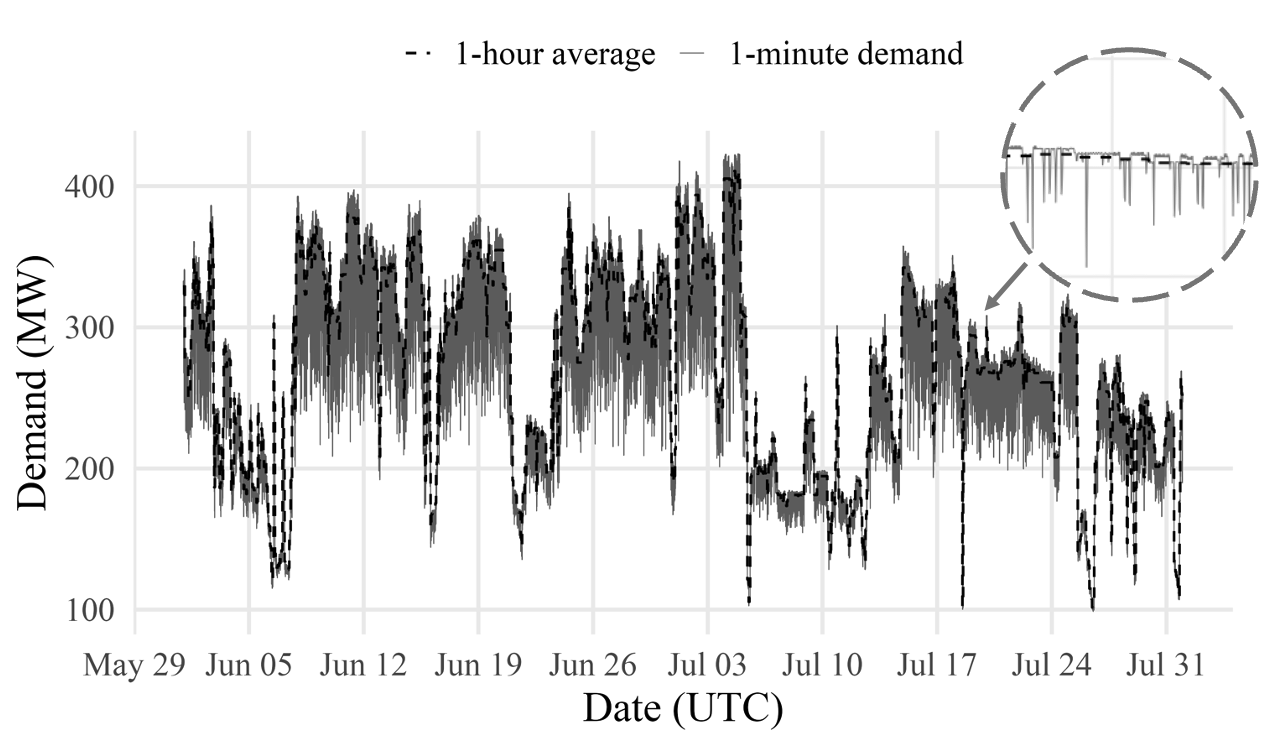}
	\caption{Synthetic AIDC training demand during the study period.}
	\label{fig:test_training}
\end{figure}

\begin{figure}
	\centering
	\includegraphics[width=0.9\linewidth]{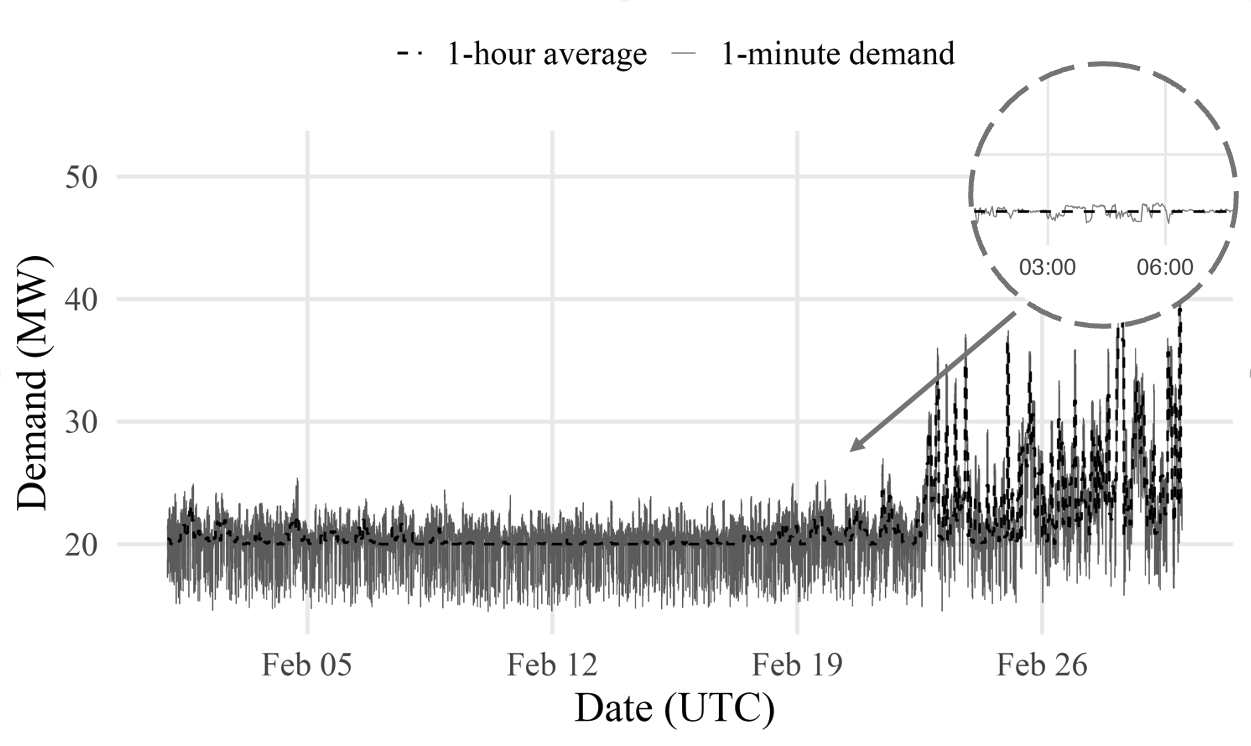}
	\caption{Synthetic AIDC inference demand during the study period.}
	\label{fig:test_infer}
\end{figure}

\subsection{Distribution and Variance Properties}\label{sec:distribution}

Figures \ref{fig:test_training} and \ref{fig:test_infer} present the demand series over the study periods for the training and inference datasets, respectively. Training demand ranges from approximately 100 MW to slightly above 400 MW, with lower demand during the second half of the study period. Inference demand remains close to the 20~MW idle level for the first three weeks because the BurstGPT trace contains no API requests between 1 and 20 February, leaving only low-volume conversational traffic. API requests resume on 21--22 February and account for approximately 80\% of the tokens submitted in the final week. Their bursty arrivals produce frequent hourly peaks of 30--39~MW, and a cluster of long-response requests on 28 February produces the maximum hourly demand of approximately 48~MW. The final-week mean (25~MW) nevertheless remains below the monthly means of the training period (26--38~MW). The trace does not document the reason for the interruption in API traffic, and its calendar dates are inferred. Training demand exhibits abrupt changes associated with job starts and completions. Inference demand also fluctuates but shows no comparable spikes on the selected day.

The benefit of one-minute feedback depends on how much demand varies within each hour, which hourly scheduling cannot follow. This is quantified by decomposing total variance into variation between hourly means and variation within individual hours,
\begin{equation}
	\sigma_{\mathrm{total}}^2
	=
	\sigma_{\mathrm{between}}^2
	+
	\sigma_{\mathrm{within}}^2,
\end{equation}
where $\sigma_{\mathrm{between}}^2$ is the variance of the hourly means and $\sigma_{\mathrm{within}}^2$ is the average variance within hours. The within-hour share $\sigma_{\mathrm{within}}^2/\sigma_{\mathrm{total}}^2$ is 3.0--4.7\% at $f_\sigma=1$, and the scaling factor $f_\sigma$ varies it from 0.8--2.6\% at $f_\sigma=0.5$ to 9.4--13.4\% at $f_\sigma=2$. The value of battery actions depend on where base generation capacity sits within the load distribution. Campus net demand remains positive throughout the training set (minimum 1.46~MW), so surpluses arise only with base generation. With base generation capacity set as a fraction $f^{\max}_{\mathrm{base}}$ of a reference load (defined in Section~\ref{sec:res}), capacity reaches approximately median demand at $f^{\max}_{\mathrm{base}}=0.50$ for AIDC inference, 0.65 for campus net demand, and 0.70 for AIDC training.

\subsection{Forecaster Training}
\label{sec:forecasters} 

The MIQP solvers require forecasts of uncertain operating conditions such as demand and PV production. Considering that this paper studies the impact of forecast accuracy on the optimizers' performance trade-off, there is a need for forecast residual profiles with reasonable fidelity. To obtain such profiles, autoregressive time series forecasting methods are used to provide a realistic baseline error distribution. Note that developing a highly accurate forecasting method is neither within the scope nor likely to have a considerable impact on the study findings, as different levels of forecast error are generated by linearly scaling the forecast residuals. Thus, let $\hat{x}_{t+h|t}$ denote the original forecast of the operating condition $x_{t+h}$. The scaled forecast is defined as
\begin{equation}
	\hat{x}_{t+h|t}^{f_{\mathrm{nois}}}
	=
	x_{t+h}
	+
	f_{\mathrm{nois}}\left(\hat{x}_{t+h|t}-x_{t+h}\right),
	\label{eq:scaled_error}
\end{equation}
where $f_{\mathrm{nois}}$ controls the magnitude of the forecast error. When $f_{\mathrm{nois}}=0$, the scaled forecast equals the realized values, i.e., a perfect forecast, while $f_{\mathrm{nois}}=1$ reproduces the original forecast. Other values represent lower or higher forecast-error levels and are used to identify the error level at which OCL performs on par with forecast-based MIQP.

Separate forecasting models were trained for each series using the MLForecast package in Python. Candidate models included LightGBM, histogram-based gradient boosting, random forest, and XGBoost. Model selection was performed using rolling time-series cross-validation entirely within the training set. A total of 24 validation windows were used by default. At each validation cutoff, the model was trained using all observations available up to that point and evaluated over a forecast horizon corresponding to the MIQP look-ahead horizon. The validation cutoff was then advanced by one day and the procedure repeated. The selected models, LightGBM for campus demand and AIDC inference and XGBoost for campus PV and AIDC training, were then retrained on the full training set. 

The candidate models incorporate both short-term and seasonal information through lagged observations. At hourly resolution, the lag structure includes recent observations together with daily and weekly lags, including 24- and 168-hour terms. Selected models additionally use rolling mean, standard deviation, minimum, and maximum statistics, together with calendar features such as hour of day and day of week. For each candidate, forecast accuracy is evaluated across all CV windows using a combined selection criterion $S=M+\lambda|\mathrm{Bias}|$, where $M$ denotes the primary accuracy metric and $\lambda$ controls the penalty assigned to systematic forecast bias. RMSE is used for demand and PV forecasting and $\lambda = 1$ is selected to weight accuracy and bias equally, expressed in MW.

\textit{Forecaster Accuracy:} At a one-hour lead, the forecasters reduced MAE relative to daily persistence by 60.0\% for campus demand, 53.5\% for campus PV, 30.3\% for AIDC inference, and 60.9\% for AIDC training, with MAPEs of 1.70\%, 31.9\% (daytime), 5.57\%, and 9.17\%, respectively. Accuracy degraded over the 6-hour MIQP horizon. At a 6-hour lead, campus demand and AIDC inference forecasts remained 27\% and 3.9\% ahead of persistence, whereas campus PV and AIDC training forecasts fell behind it from a 5-hour lead, by 11\% and 5.8\% at 6 hours, the latter with a positive bias growing to 39~MW.\footnote{Although only the first action is applied, it is chosen after optimizing over the full horizon, so later-lead errors still affect battery decisions. In the second half of the test period, AIDC training demand settles at a steady, lower level (252~MW on average, compared with 354~MW in training). Persistence benefits from this stability, whereas the forecaster predicts the increases that usually followed such low levels in training, and this error accumulates over recursive multi-step forecasts.}

\subsection{Rolling-Horizon MIQP Benchmark}\label{sec:receding}
To provide a fair comparison between OCL and predict-and-optimize approaches, MIQP benchmark is evaluated in a rolling-horizon setting. At each time step $t$, the MIQP is solved over a fixed look-ahead horizon of $H=6$ hours using the information available at time $t$. No terminal SOC constraint is imposed since requiring a return to the initial SOC within 6 hours largely prevents battery use as the optimization horizon keeps rolling. Longer Oracle horizons (12 hours, 24 hours and full period) substantially reduce loss only at low base generation where OCL underperforms, while changes are small at higher base generation where OCL performs well.

The MIQP requires future values of uncertain operating parameters, including load and PV production. For benchmarking purposes, three information settings, oracle, persistence, and noisy forecasts were considered. In the oracle setting, the solver is provided perfect future information, i.e.,
\begin{equation}
	\hat{x}_{t+h|t}=x_{t+h}.
\end{equation}
For the persistence setting, forecasts of the operating conditions are constructed using the value observed at the corresponding time on the previous day, i.e.,
\begin{equation}
	\hat{x}_{t+h|t}=x_{t+h-24}.
\end{equation}
The oracle model provides a perfect-information reference within the  horizon and hourly resolution, while Persistence uses historical information without forecast and represents the minimum accuracy a forecasting model should deliver.

The noisy forecast setting uses imperfect predictions provided by the trained forecasting models, scaled by \eqref{eq:scaled_error} with $f_{\mathrm{nois}}=1$ unless stated otherwise.

\subsection{Evaluation}
\label{sec:evaluation_metrics}
The schedules produced by each method are saved, and their performance is calculated using the realized demand and PV output. Each method's dispatch decisions are held constant throughout its respective control intervals, while realized cost is calculated at 1-minute resolution. Thus, all methods are evaluated on the same data, regardless of their resolution. 

The primary evaluation metric is the accumulated objective in \eqref{eq:MIQP_objective} over the test period, evaluated at one-minute resolution, i.e.
$J_\mathrm{method} = \sum_{t=1}^{T} \left(p^{\mathrm{grid}}_{t}\right)^2\Delta t$, with $\Delta t = 1/60$~h,
where $T$ is the number of one-minute intervals in the test period. Additionally, performance relative to the benchmarks are computed for comparison:
\begin{equation}
	r =\frac{J_{\mathrm{method}}-J_{\mathrm{Oracle}}}
	{J_{\mathrm{Oracle}}},
	\quad 
	r_{\mathrm{norm}} =
	\frac{J_{\mathrm{method}}-J_{\mathrm{Oracle}}}
	{J_{\mathrm{Noisy}}-J_{\mathrm{Oracle}}}, 
	\label{eq:perc}
\end{equation}
where $J_{\mathrm{Oracle}}$ and $J_{\mathrm{Noisy}}$ are the losses of the Oracle and Noisy MIQP schedules, and a negative $r$ indicates lower loss than Oracle MIQP. The normalized ratio $r_{\mathrm{norm}}$ also includes the Noisy benchmark, so that $r_{\mathrm{norm}}=1$ and $r_{\mathrm{norm}}=0$ correspond to the Noisy and Oracle losses, respectively, while values below 1 and below 0 indicate lower loss than Noisy and Oracle MIQP, respectively.

\section{Results}\label{sec:res}
In this section, OCL is compared with the benchmarks across the three datasets, varying base generation, within-hour variability, battery size, and forecast error. The base-generation limit is set relative to a reference load $P^{\mathrm{ref}}$ as
$\bar{p}^{\mathrm{base}} = f^{\max}_{\mathrm{base}} P^{\mathrm{ref}}$, where $P^{\mathrm{ref}}$ is the 99.9th percentile of hourly training-window load\footnote{For AIDC inference, $P^{\mathrm{ref}}$ is computed over the test window instead. The inference training window contains isolated demand peaks inherited from the original workload trace, which inflate the reference load and shift the base-generation range away from typical demand.}. The battery power limits are $\bar{p}^{\mathrm{ch}}=\bar{p}^{\mathrm{dis}} \in \{1/3,2/3,1\} \times P^{\mathrm{ref}}$, with corresponding energy capacities $\bar{e} = (3\,\mathrm{h})\,\bar{p}^{\mathrm{ch}}$, denoted by \texttt{ess1x}, \texttt{ess2x}, and \texttt{ess3x}, respectively. Charging and discharging efficiencies are $\eta^{\mathrm{ch}}=\eta^{\mathrm{dis}}=0.9$. The within-hour variability factors are $f_\sigma \in \{0.5,1,1.5,2\}$, as discussed in Section \ref{sec:distribution}.

\begin{figure}
	\centering
	\includegraphics[width=0.9\linewidth]{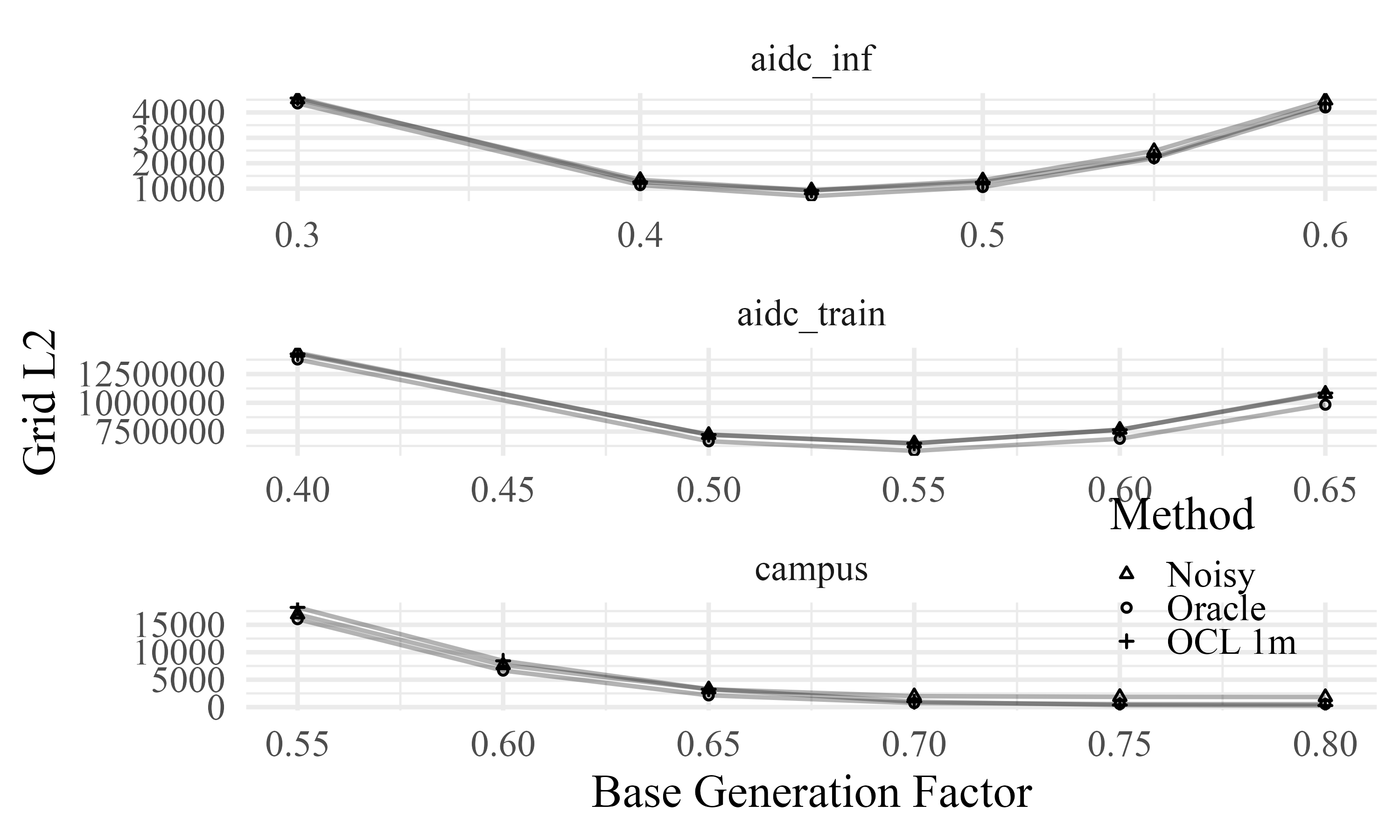}
	\caption{Grid L2 over base generation}
	\label{fig:gridl2base}
\end{figure}

Overall, the results depend largely on base generation relative to net demand. As shown in Fig. \ref{fig:gridl2base}, Grid L2 loss decreases for all methods as $f^{\max}_{\mathrm{base}}$ increases on the campus dataset. For both AIDC datasets, the loss follows a U-shape since the base generation is fixed at a constant; hence, insufficient base generation results in grid import while excessive base generation increases grid export. Particular attention is paid to the useful operating range of $ f^{\max}_{\mathrm{base}} $, where alternating generation surplus and deficit create opportunities for battery charging and discharging. Throughout the results section, finer resolution OCL updates (1 min) are considered as the main controller and are compared with hourly Oracle, Noisy, and Persistence MIQP. OCL with hourly updates (1h) is included for comparison to assess the benefit of frequent feedback.

\begin{table}[htbp]
	\centering
	\caption{Deviation of Loss from Oracle baseline (\%) for battery configuration \texttt{ess2x}.}
	\label{tab:oracle_deviation}
	\begin{tabular}{lr rr rr}
		\toprule
		Source & $f^{\max}_{\mathrm{base}}$
		& OCL (1m) & OCL (1h) & Noisy & Pers. \\
		\midrule
		\multirow{4}{*}{Campus}
		& 0.60 & 26.48 & 36.18 & \textbf{14.74} & 46.31 \\
		& 0.65 & 51.78 & 98.55 & \textbf{51.25} & 200.67 \\
		& 0.70 & \textbf{31.73} & 258.65 & 164.70 & 742.89 \\
		& 0.75 & \textbf{-33.01} & 345.90 & 234.79 & 1073.86 \\
		\cmidrule(lr){2-6}
		\multirow{4}{*}{AIDC inference}
		& 0.45 & \textbf{31.80} & 38.46 & 33.37 & 67.11 \\
		& 0.50 & \textbf{17.33} & 30.57 & 24.63 & 52.29 \\
		& 0.55 & \textbf{2.54} & 15.48 & 12.65 & 28.40 \\
		& 0.60 & \textbf{3.22} & 8.54 & 6.64 & 15.27 \\
		\cmidrule(lr){2-6}
		\multirow{4}{*}{AIDC training}
		& 0.50 & 8.68 & 10.91 & \textbf{8.32} & 25.22 \\
		& 0.55 & 11.44 & 13.39 & \textbf{11.21} & 31.31 \\
		& 0.60 & \textbf{11.35} & 13.18 & 11.47 & 29.01 \\
		& 0.65 & 10.24 & 10.89 & \textbf{9.58} & 21.07 \\
		\bottomrule
	\end{tabular}
\end{table}

\subsection{Effect of Base Generation}
\begin{figure}
	\centering
	\includegraphics[width=0.9\linewidth]{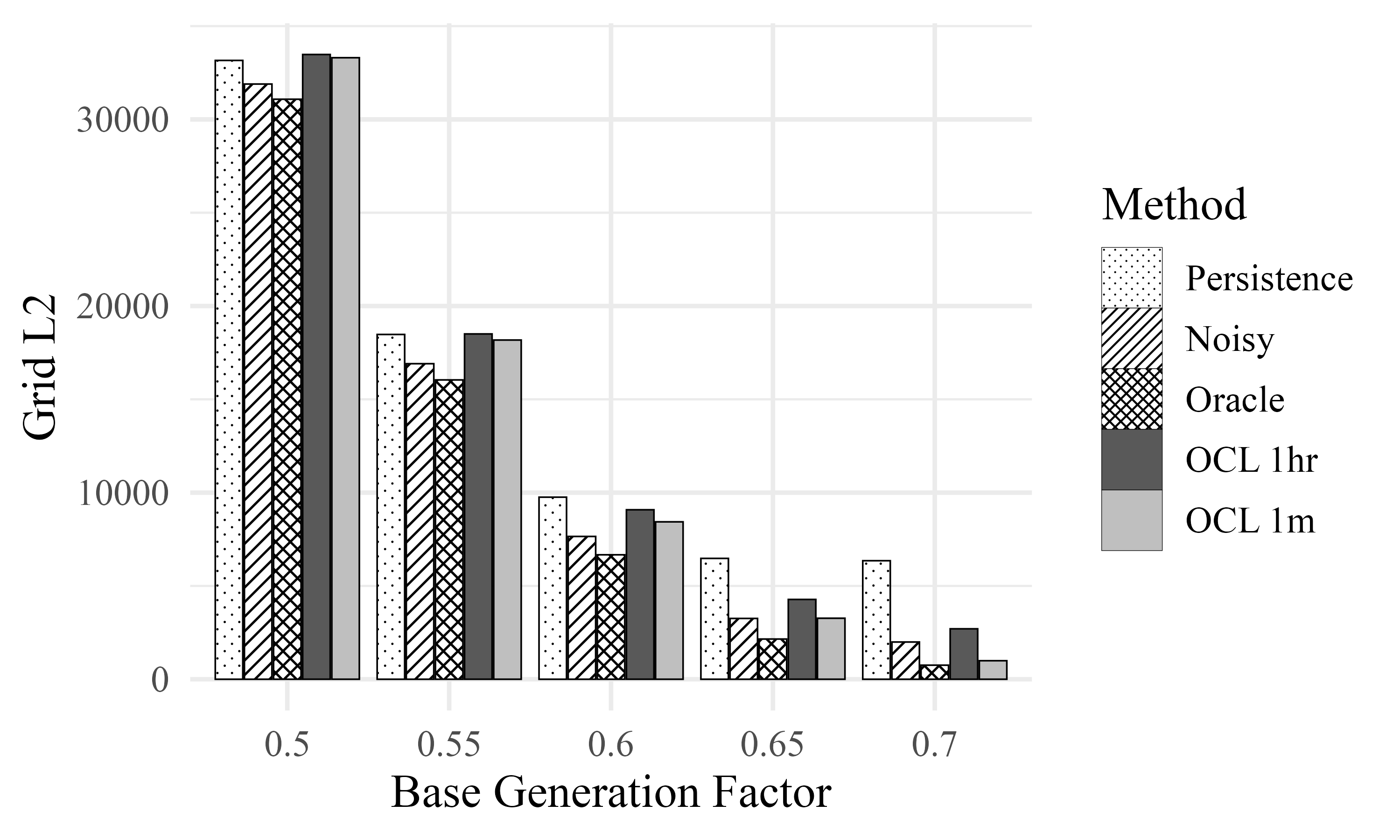}
	\caption{OCL vs. MIQP Comparison with different $f_{\mathrm{base}}^{\max}$ limits and resolution}
	\label{fig:gridl2overall}
\end{figure}

Figure \ref{fig:gridl2overall} presents the Grid L2 loss for each method on the campus dataset with $f_\sigma=1$ and battery configuration \texttt{ess2x}. At low base-generation levels, OCL produces higher losses than all MIQP benchmarks, including Persistence. As base generation capacity increases, OCL outperforms Noisy and Persistence MIQP and approaches the performance of Oracle MIQP. At $f^{\max}_{\mathrm{base}}=0.75$ (Table \ref{tab:oracle_deviation}), OCL with one-minute updates achieves lower loss than the Oracle benchmark.

For the Noisy model, the percentage deviation from the Oracle baseline is 5.42\% at $f_{\mathrm{base}}^{\max}=0.55$, increasing to 14.74\%, 51.25\%, and 164.70\% at $f_{\mathrm{base}}^{\max}=0.60$, $0.65$, and $0.70$, respectively. The increasing deviation can be attributed to the decreasing Oracle loss as base generation increases. In contrast, OCL becomes more competitive with increasing base generation. At $f_{\mathrm{base}}^{\max}=0.55$, its loss is close to that of the Persistence model, while it outperforms at $0.60$. At $0.65$, OCL achieves approximately the same Grid L2 loss as the Noisy model, while it generates 50\% lower loss than the Noisy model at $0.70$ and 33.01\% lower loss than the hourly Oracle at $0.75$.

\begin{figure}
	\centering
	\includegraphics[width=0.8\linewidth]{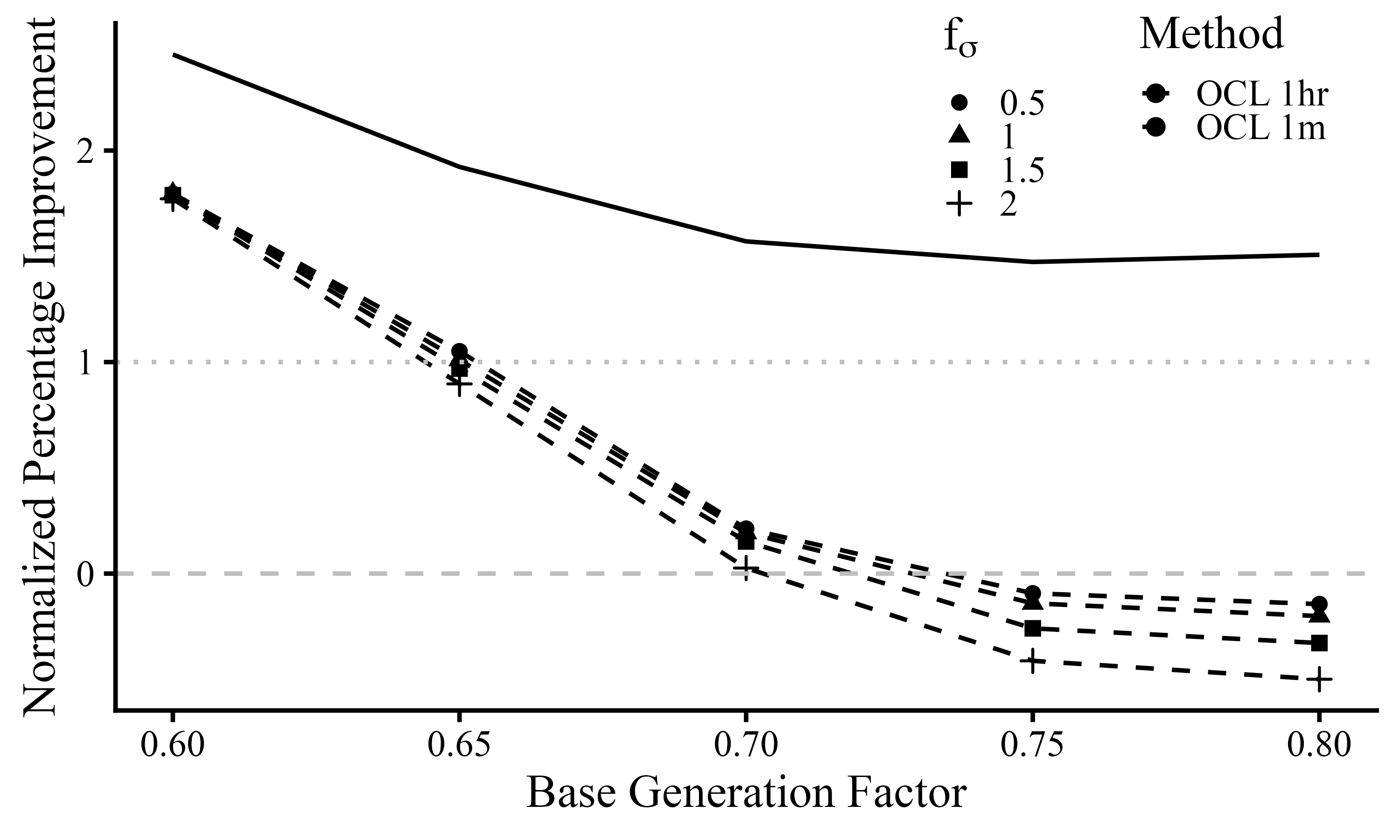}
	\caption{Normalized loss ratio $r_{\mathrm{norm}}$ of OCL against different $f_{\mathrm{base}}^{\max}$ limits and within hour variance on Campus Data.}
	\label{fig:perc_improv_campus}
\end{figure}

For the AIDC inference dataset, OCL shows a similar improvement as base generation increases. As reported in Table \ref{tab:oracle_deviation} (bold marks the lowest deviation in each row), its relative loss over Oracle decreases from 31.80\% at $f_{\mathrm{base}}^{\max}=0.45$ to 17.33\% and 2.54\% at 0.50 and 0.55, and remains low at 3.22\% at 0.60. At the lowest reported factor, OCL performs on par with Noisy  and remains better than Persistence. At 0.50, OCL overtakes the Noisy model, producing approximately 6\% lower loss. At 0.55 and 0.60, both methods approach the Oracle model, with OCL producing approximately 9\% and 3\% lower loss than Noisy, respectively. Thus, increasing base generation improves OCL's relative performance against Oracle, although its advantage over Noisy narrows at the highest factors.

For AIDC training, OCL is already competitive with Noisy MIQP and outperforms Persistence at the reported range of base generation factors, while Noisy is slightly better at most factors. OCL model's deviation from Oracle is 8.68\% at $f_{\mathrm{base}}^{\max}=0.50$, rises to 11.44\% at 0.55, and decreases to 11.35\% and 10.24\% at 0.60 and 0.65, respectively. Performance of Noisy MIQP also improves as base generation increases so that the difference between OCL and Noisy remains within approximately 0.7\%, with OCL producing lower loss only at 0.60. Unlike the campus results, OCL does not outperform Oracle in these configurations.

\subsection{Benefit of Fine-Resolution Feedback and Battery Sizing}
\begin{figure}
	\centering
	\includegraphics[width=0.8\linewidth]{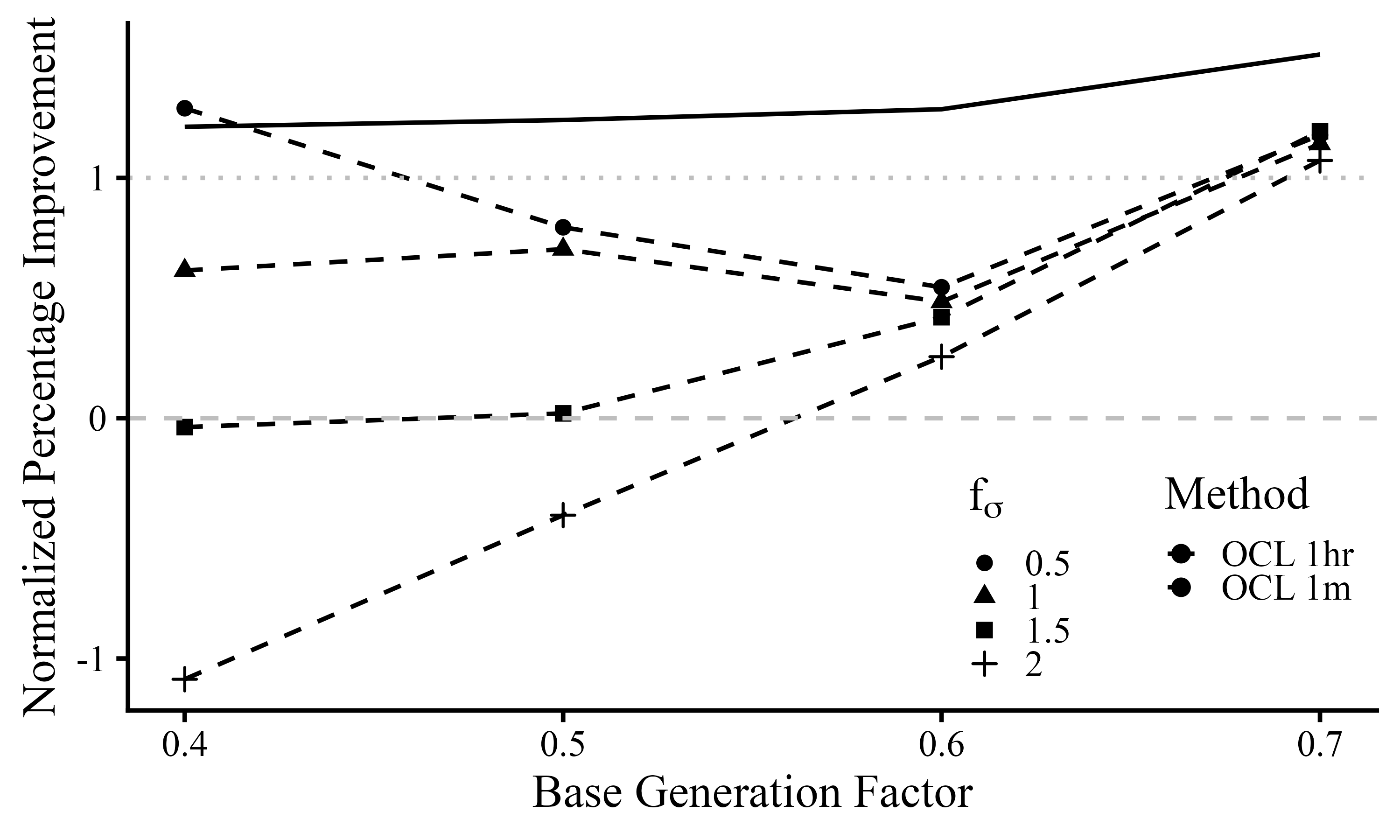}
	\caption{Normalized loss ratio $r_{\mathrm{norm}}$ of OCL against different $f_{\mathrm{base}}^{\max}$ limits and within hour variance on AIDC Inference Data.}
	\label{fig:perc_improv_inf}
\end{figure}

\begin{figure}
	\centering
	\includegraphics[width=0.8\linewidth]{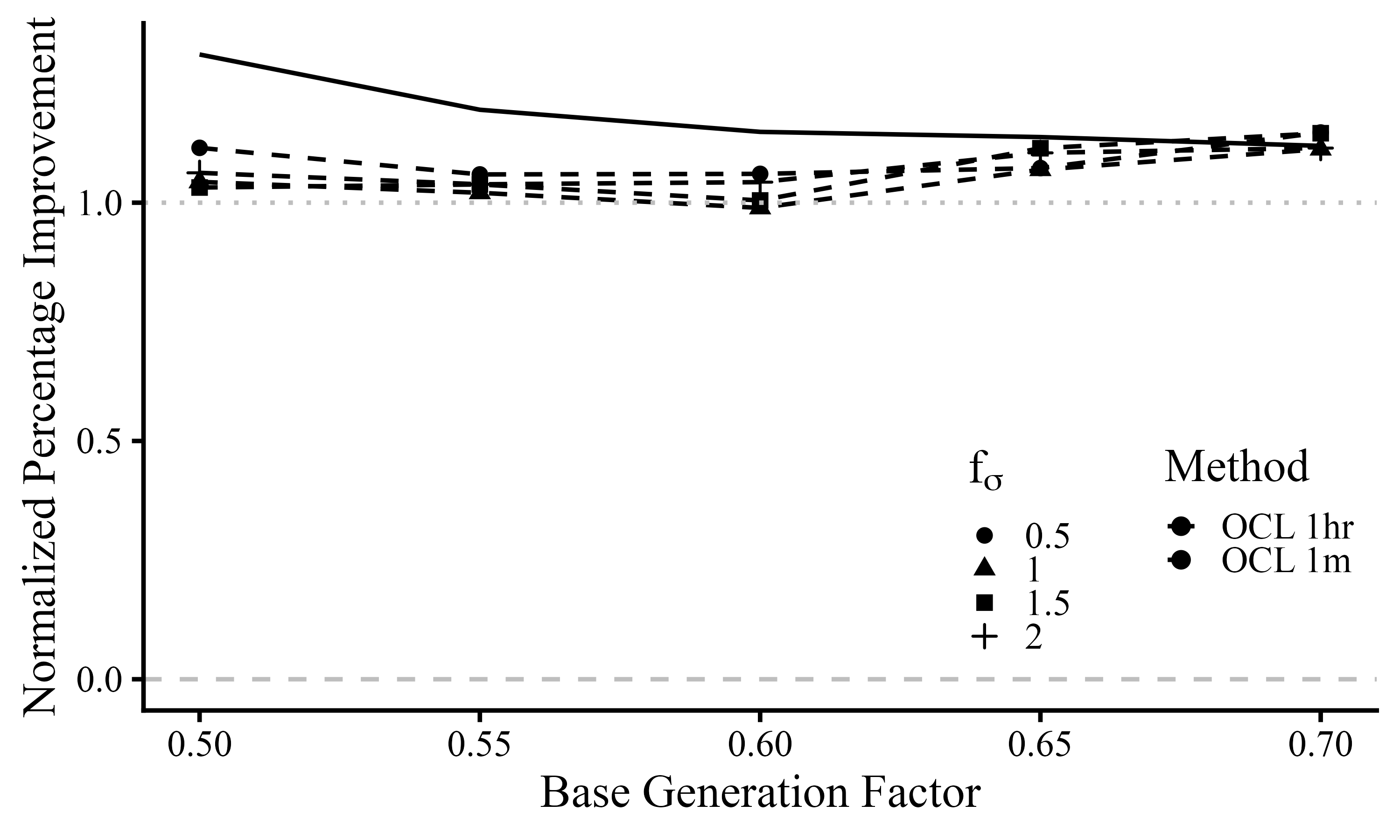}
	\caption{Normalized loss ratio $r_{\mathrm{norm}}$ of OCL against different $f_{\mathrm{base}}^{\max}$ limits and within hour variance on AIDC Train Data.}
	\label{fig:perc_improv_train}
\end{figure}

The lower loss of OCL relative to Oracle can be attributed to finer-resolution feedback. Hourly OCL baseline actions are held constant within each hour and therefore cannot respond to within-hour fluctuations. As seen in Figures \ref{fig:gridl2overall} and \ref{fig:perc_improv_campus}, more frequent feedback provides very minimal change in performance with insufficient dispatchable generation, but its impact becomes salient with higher base generation. Hourly and one-minute OCL produce similar losses at low values of $f_{\mathrm{base}}^{\max}$ but their performance patterns separate at $f_{\mathrm{base}}^{\max}=0.65$. From $f_{\mathrm{base}}^{\max}=0.70$, OCL outperforms the Noisy model with $0<r_{\mathrm{norm}}<1$ for all within-hour variations, and eventually produces $r_{\mathrm{norm}}<0$ at higher factors and outperforms Oracle. The differences between one-minute OCL results at different levels of within-hour variability are also more pronounced as base generation capacity increases. 

For the AIDC inference dataset, the benefit of finer-resolution feedback depends on both base generation and within-hour variability. As shown in Figure \ref{fig:perc_improv_inf}, hourly OCL remains above Noisy at all base-generation factors, while one-minute OCL outperforms it from 0.40 to 0.65, with the smallest normalized gap at $f_{\mathrm{base}}^{\max}=0.55$ and 0.60. Unlike the campus results, the benefit does not monotonically increase with higher base generation; the gap between OCL variants narrows  at $f_{\mathrm{base}}^{\max}=0.70$. Overall, increasing within-hour variability improves OCL performance relative to the baselines, which outperforms Oracle at $f_\sigma=2$ at 0.40 and 0.50.

For the AIDC training dataset, the performance improvement from more frequent control updates is smaller and declines with base generation. As shown in Figure \ref{fig:perc_improv_train}, at $f_\sigma=1$, one-minute OCL improves most on hourly OCL at $f_{\mathrm{base}}^{\max}=0.50$ ($r_{\mathrm{norm}}$ of 1.04 versus 1.31), and the two converge by 0.70 (1.11 versus 1.12). Within-hour variability has little effect, and $r_{\mathrm{norm}}$ stays between approximately 1.0 and 1.2 for all $f_\sigma$. Thus, high-resolution feedback improves relative performance of OCL for both inference and training, but the measured loss remains above that of the Oracle model throughout the reported range for the latter.

\begin{figure}
	\centering
	\includegraphics[width=0.9\linewidth]{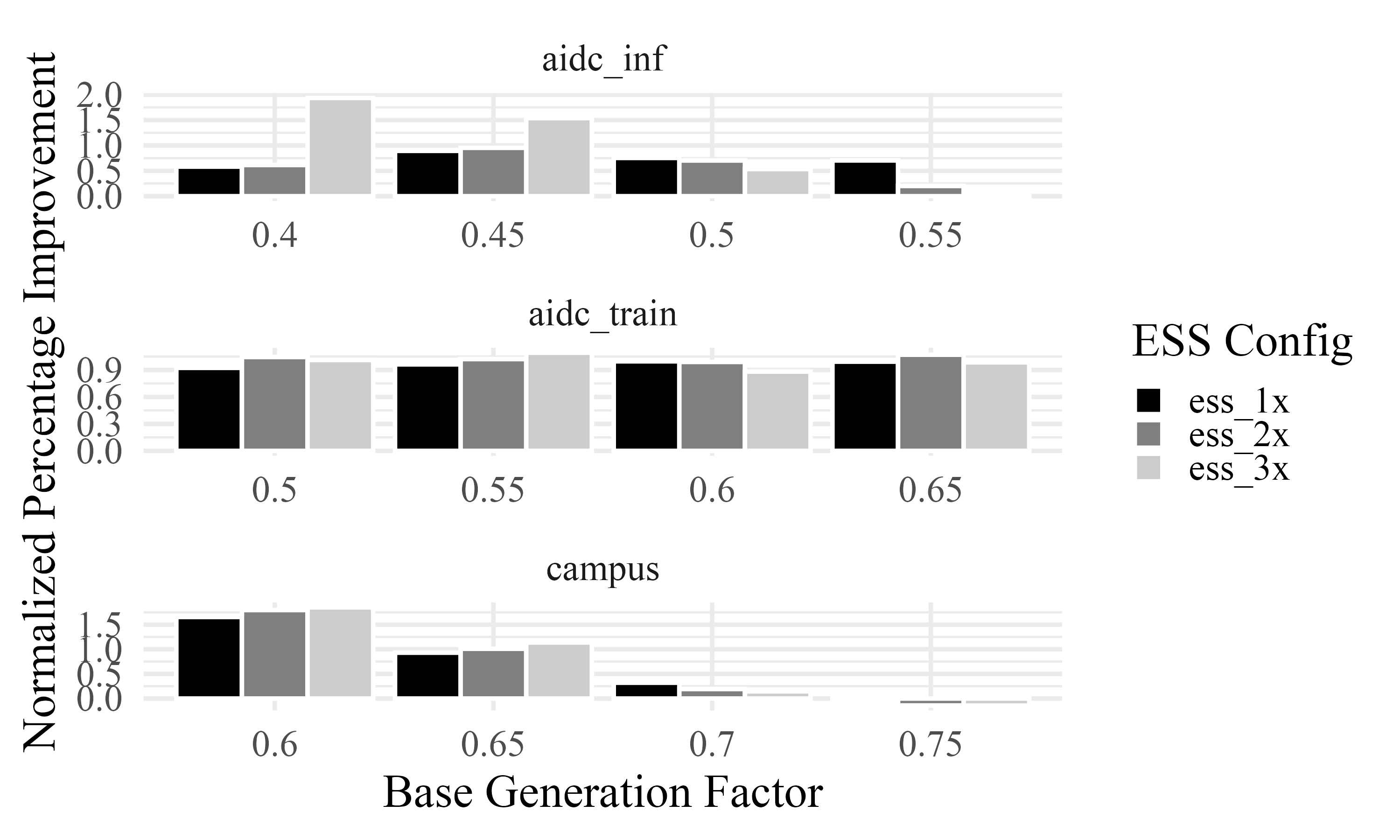}
	\caption{Normalized loss ratio $r_{\mathrm{norm}}$ of OCL with different battery sizes}
	\label{fig:perc_improv_batt}
\end{figure}

Finally, battery sizing also affects the relative performance of OCL. Figure \ref{fig:perc_improv_batt} compares $r_{\mathrm{norm}}$ for the three battery configurations on the three data sources at $f_\sigma = 1$ and $f_{nois}=1$. For AIDC inference, the effect of battery size depends on base generation: at the two lowest factors, \texttt{ess3x} increases $r_{\mathrm{norm}}$ above 1, whereas at 0.50 and 0.55, larger batteries reduce $r_{\mathrm{norm}}$ from approximately 0.7 with \texttt{ess1x} to 0.53 at 0.50 and 0.07 at 0.55. For campus and AIDC training, battery size has a marginal effect on the relative performance of OCL.

In the resulting AIDC schedules, the proportion of time steps when battery was charged or discharged varies with battery size, whereas it remains unchanged in the campus schedules. Across the battery sizes, these proportions differ by approximately 10 percent for AIDC training and 5 percentage points for AIDC inference. These results suggest that larger batteries can give OCL greater flexibility to reduce grid exchanges. In the runs without a battery, one-minute OCL achieves lower campus loss than every MIQP benchmark, including Oracle, at all factors (by 1\% at 0.60 rising to 30\% at 0.75), while removing storage raises Oracle's loss by 35--123\%. Therefore, Oracle's advantage at intermediate factors stems mainly from scheduling the battery with hindsight.

\begin{table}[t]
	\centering
	\caption{Breakeven forecast-error factors at which OCL and Noisy MIQP
		achieve equal Grid L2 loss.}
	\label{tab:breakeven_noise}
	\begin{tabular}{cr| cr| cr}
		\toprule
		\multicolumn{2}{c}{Campus}
		& \multicolumn{2}{c}{AIDC Inference}
		& \multicolumn{2}{c}{AIDC Training} \\
		\cmidrule(lr){1-2}
		\cmidrule(lr){3-4}
		\cmidrule(lr){5-6}
		$f_{\mathrm{base}}^{\max}$ & $f_{\mathrm{nois}}$
		& $f_{\mathrm{base}}^{\max}$ & $f_{\mathrm{nois}}$
		& $f_{\mathrm{base}}^{\max}$ & $f_{\mathrm{nois}}$ \\
		\midrule
		0.50 & 1.79 & 0.40 & 0.69 & 0.50 & 1.02 \\
		0.55 & 1.64 & 0.45 & 0.97 & 0.55 & 1.01 \\
		0.60 & 1.38 & 0.50 & 0.79 & 0.60 & 0.99 \\
		0.65 & 1.00 & 0.55 & $<0.50$ & 0.65 & 1.07 \\
		0.70 & $<0.50$ & 0.60 & 0.71 & 0.70 & 1.11 \\
		0.75 &  -  & 0.65 & 0.92 & 0.75 & 1.07 \\
		\bottomrule	
	\end{tabular}
\end{table}

OCL also becomes more competitive as forecast accuracy deteriorates. Table \ref{tab:breakeven_noise} reports the breakeven forecast-error factors at which OCL and Noisy MIQP achieve equal loss. These factors vary substantially with the dataset and base-generation level. For AIDC training, they range from approximately 0.99 to 1.11 without a clear trend. For campus, the breakeven factors are 1.79 at 0.50, decrease to 1.64, 1.38 and 1.00 at 0.55--0.65, and fall below 0.5 from 0.70. For AIDC inference, they range between 0.69 and 0.97 with falling below 0.5 at 0.55. Thus, sufficient base generation allows OCL to match MIQP scheduling even when the latter uses more accurate forecasts.


\subsection{Mechanism of the OCL Response}
\label{sec:ocl_mechanism}

\begin{figure}
	\centering
	\includegraphics[width=0.9\linewidth]{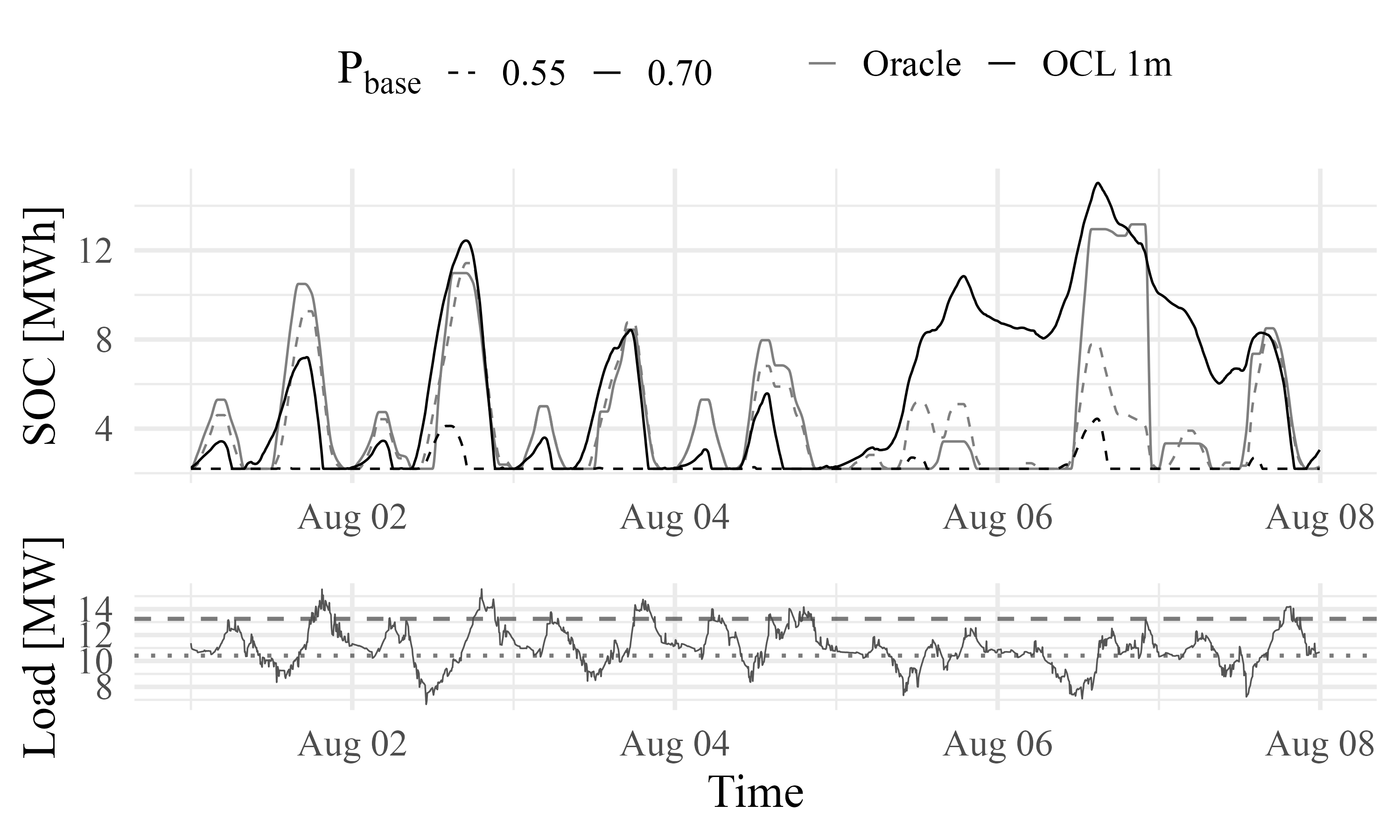}
	\caption{Comparison of SOC when $f^{\max}_{\mathrm{base}} = 0.55$ and 0.7}
	\label{fig:soc_comparison}
\end{figure}

The battery SOC patterns provide further insight into OCL behaviour. Figure \ref{fig:soc_comparison} compares the SOC trajectories produced by the MIQP benchmarks and OCL for $f^{\max}_{\mathrm{base}} \in \{0.55,0.7\}$ during a week in August. At $f_{\mathrm{base}}^{\max}=0.55$, OCL charges the battery during periods of low net demand, but its SOC peaks remain below approximately 4~MWh. Oracle MIQP generally produces higher SOC peaks, reaching approximately 12 MWh.  When base generation capacity increases to $f_{\mathrm{base}}^{\max}=0.7$, Oracle MIQP produces generally higher SOC peaks but the difference is more pronounced with OCL which charges the battery to high levels of SOC between August 6th to August 8th, during periods of low net demand.

These trajectories show how the available base production capacity changes battery operation. At low capacity, OCL frequently reaches $\underline{e}$, leaving no stored energy available for further discharge. At higher base generation capacity, OCL repeatedly reaches $\bar{e}$, which limits further charging during those periods. It subsequently discharges toward $\underline{e}$ as net demand increases. Therefore, the larger SOC cycles indicate a change in battery use, even though this does not indicate better allocation of stored energy across future periods.

This behaviour is consistent with the gradient of the loss,
\begin{align} 
	\nabla \ell_t = \left(\frac{\partial \ell_t}{\partial p_{t}^{\mathrm{base}}},\frac{\partial \ell_t}{\partial p_{t}^{\mathrm{b}}} \right) = (-2p_{t}^{\mathrm{grid}}, 2p_{t}^{\mathrm{grid}}) 
\end{align} where 
$
p_{t}^{\mathrm{grid}} = d_t - pv_t - p_{t}^{\mathrm{base}} + p_{t}^{\mathrm{b}}.
$
When $p_t^{\mathrm{grid}}>0$, the next gradient update tends to increase base generation and reduce battery power, moving the battery toward discharge. When $p_t^{\mathrm{grid}}<0$, the update tends to reduce base generation and move the battery toward charging. The candidate action is  projected onto the feasible operating region defined by the base generation limits, battery power limits, and SOC constraints.


\subsection{Practical Insights}
The results suggest several recommendations for microgrid operators with self-consumption maximization objectives. Where firm generation is sized near or above typical net demand, a lightweight feedback controller with a high execution rate should be considered before investing in forecast-based and/or programming optimal scheduling systems, particularly for microgrids without storage, where 1-minute OCL outperformed the hourly Oracle. Sites with firm or dispatchable generation and limited storage should therefore prioritize high-resolution metering and fast actuation over long-term database needs for time series forecasting, cloud-based resources for gathering exogenous data such as weather information, and computation for programming-heavy optimizers. Operators should also weigh costs not captured by loss metrics. Conventional optimization pipelines require extensive retraining and monitoring, and are highly vulnerable to distribution shifts. To the contrary, OCL relies only on the latest measurements and holds no trained model, so a data outage or a change in the operational paradigm, while not explicitly tested here, is intuitively expected to have a considerably lower impact on the performance fidelity compared to conventional methods. Forecast-based scheduling remains preferable when base generation is low or when stored energy or charging capacity must be reserved for long deficits or surpluses, such as resiliency applications. The relative value of feedback and lookahead  depends on the timing and duration of surpluses and deficits, alongside the available generation and storage capacity.

\section{Conclusion}\label{sec:conclusion}
This study evaluated online convex learning against rolling-horizon MIQP scheduling under forecast uncertainty using campus and synthetic AI data center demand profiles. The experiments identified operating ranges in which OCL outperforms forecast-based MIQP, with its relative performance depending on base generation, battery sizing, within-hour variability, forecast accuracy, and control frequency. Sufficient base generation reduced the breakeven forecast-error for campus, and for AIDC inference up to $f^{\max}_{\mathrm{base}}=0.55$, which allowed OCL to match MIQP even when forecast models were more accurate than the trained forecasters. With one-minute feedback, OCL achieved lower loss than hourly Oracle in some configurations. These cases suggest that finer control resolution can improve performance more than perfect foresight at a coarser resolution.

Several limitations qualify these results. The AIDC profiles are synthetically constructed over one- and two-month test windows, so they represent workload patterns rather than measured facility demand. The objective penalizes imports and exports symmetrically and campus heat demand that would constrain CHP dispatch is ignored. The campus PV forecaster is also tested on a different season than its training set, which may weaken Noisy MIQP performance. For AIDC training, the forecaster is weak, with a last-value forecast achieving lower MAE (30.2 versus 54.2~MW at a 6-hour lead). Since the breakeven $f_{\mathrm{nois}}$ for this profile is close to 1 (Table~\ref{tab:breakeven_noise}), a moderately more accurate forecaster would favour MIQP. Finally, combining hourly MIQP scheduling with minute-level feedback correction \cite{lesage2019online} could capture the benefits of both approaches and is left for future work.

\bibliographystyle{IEEEtran}
\bibliography{refs}

\end{document}